\documentclass[11pt,reqno]{amsart}
\usepackage[T1]{fontenc}
\usepackage{lmodern,mathtools,amssymb,enumitem}
\usepackage[expansion=false]{microtype}
\usepackage[a4paper,textwidth=156mm,textheight=226mm,centering]{geometry}
\usepackage{cite}
\usepackage[hidelinks]{hyperref}
\hypersetup{pdftitle={On the uniqueness of Angenent's torus among reflection-symmetric self-shrinkers of revolution},pdfauthor={Peng Peng},pdfsubject={Uniqueness for self-shrinkers of revolution symmetric about a hyperplane perpendicular to the rotation axis}}
\numberwithin{equation}{section}
\allowdisplaybreaks[2]
\newtheorem{theorem}{Theorem}[section]
\newtheorem{lemma}[theorem]{Lemma}
\newtheorem{proposition}[theorem]{Proposition}
\newtheorem{corollary}[theorem]{Corollary}
\theoremstyle{remark}
\newtheorem{remark}[theorem]{Remark}
\title[On the uniqueness of Angenent's torus]{On the uniqueness of Angenent's torus among reflection-symmetric self-shrinkers of revolution}
\author{Peng Peng}
\address{School of Mathematical Sciences, Fudan University, Shanghai 200433, P.\ R.\ China}
\email{20110180011@fudan.edu.cn}
\begin{document}

\begin{abstract}
For every $n\ge 2$, we prove the uniqueness of Angenent's torus among compact embedded self-shrinking tori of revolution in $\mathbb R^{n+1}$ that are symmetric with respect to a hyperplane perpendicular to the axis of rotation.
\end{abstract}
\maketitle

\section{Introduction}
A rotationally symmetric self-shrinker in $\mathbb R^{n+1}$ is generated by rotating a profile curve in the $(x,r)$-plane about the $x$-axis. We study tori that are also symmetric with respect to the hyperplane $x=0$, perpendicular to the axis of rotation. We follow the notation and the main ideas of our earlier paper~\cite{Peng}, where we studied solutions of the profile curve equation that start at $(0,R)$ with horizontal tangent. As the initial radius $R$ varies, the first vertical points of these solutions form two curves, denoted by $L_1$ and $L_2$. An intersection of $L_1$ and $L_2$ gives a closed profile curve symmetric with respect to the $r$-axis. Rotating this curve about the $x$-axis gives an embedded self-shrinking torus. Thus the uniqueness question leads to the problem of determining how many times $L_1$ and $L_2$ intersect.

This paper continues the author's doctoral dissertation, \emph{On the existence and uniqueness of rotationally symmetric embedded self-shrinking tori}~\cite{PengThesis}, submitted to Fudan University in March 2026. Most of the ideas and conjectures studied here originated in the dissertation. The author's earlier paper~\cite{Peng} presents the work in Chapter~4 of the dissertation, where we proved the comparison theorem and showed that $L_1$ and $L_2$ intersect. The dissertation also gave numerical examples suggesting that $L_2$ changes its direction after the intersection. This motivates the question of how large a region of monotonicity suffices for uniqueness.

We prove that every intersection lies in $0<x<\sqrt2$. The same bound for the axial half-width of the profile curve was also obtained by Liu~\cite[Proposition~4.3]{Liu}, Duan~\cite[Lemma~6]{Duan} (for $n=2$), and Perdomo and Wei~\cite[Proposition~3.2]{PW}. On each branch whose first vertical point lies in this strip, we prove the strict inequality $\eta>0$ required by the comparison theorem. These two results give the following conclusion.

\begin{theorem}\label{thm:main}
Let $n\ge2$. For both families, if $x_R<\sqrt2$, then $\eta_R(r)>0$ for $R<r\le\bar R$, where $(x_R,\bar R)$ is the first horizontal point of the inverse graph in the coordinates defined below. The curves $L_1$ and $L_2$ intersect at exactly one point. Up to orthogonal transformations, the corresponding torus is the unique compact embedded rotational self-shrinker of type $\mathbb S^1\times\mathbb S^{n-1}$ whose profile curve is symmetric with respect to the $r$-axis, in the normalization of equation~\eqref{eq:arclength}.
\end{theorem}

To pass from the intersection statement to the geometric conclusion, we must also show that every embedded profile curve with this reflection symmetry is obtained from the two families. For this purpose we prove a lower bound for solutions whose initial radii lie between the cylinder and the sphere. Together with the upper bound for the outer family, it excludes the remaining initial radii and shows that the closed profile curve is strictly convex.

Yile Liu~\cite{Liu} of Lehigh University was the first to prove the uniqueness assertion in Theorem~\ref{thm:main} for all $n\ge2$ under the assumption of reflection symmetry. Liu shared his manuscript with the author on October 7, 2026. The author subsequently sent Liu a manuscript proving the same assertion for $n\ge3$. For $n=2$, our uniqueness assertion is a special case of the theorem of Xiuqing Duan~\cite{Duan} on embedded self-shrinking tori of revolution in $\mathbb R^3$. For every $n\ge2$, it is a special case of the theorem of Oscar Perdomo and Guoxin Wei~\cite{PW}. Both works prove uniqueness without assuming reflection symmetry. In each case, a key step is to show that every simple closed profile curve is symmetric about the $r$-axis.

For general self-shrinking tori in $\mathbb R^3$, Palasek \cite{Palasek} proved the existence of a compact embedded self-shrinking torus without rotational symmetry. Thus the Angenent torus is unique in the rotationally symmetric class, while there are other compact embedded self-shrinking tori.

\subsection{The profile curve equation and the two families}

We use the normalization in which the shrinking sphere has radius $\sqrt{2n}$.
If $s$ denotes Euclidean arclength and $\theta$ the oriented angle with the
positive $x$-axis, the profile curve satisfies
\begin{equation}\label{eq:arclength}
 \dot x=\cos\theta,\qquad \dot r=\sin\theta,\qquad
 \dot\theta=\left(\frac{n-1}{r}-\frac r2\right)\cos\theta
                    +\frac x2\sin\theta .
\end{equation}
Here the dot denotes differentiation with respect to $s$. If the solution starts at $(0,R)$ with horizontal tangent, we write $r=u_R(x)$. Then

\begin{equation}\label{eq:u}
 \frac{u''}{1+(u')^2}
 =\frac{n-1}{u}-\frac u2+\frac x2u',
 \qquad u(0)=R,\quad u'(0)=0,
\end{equation}
and the inverse graph $x=g_R(r)$ satisfies
\begin{equation}\label{eq:g}
 \frac{g''}{1+(g')^2}
 =\left(\frac r2-\frac{n-1}{r}\right)g'-\frac g2.
\end{equation}

We denote the inverse graph by $g_R$. To use the same sign for $g_R'$ in both families, we allow $r<0$ and use the invariance of \eqref{eq:arclength} under reflection in the $x$-axis, with the corresponding reversal of the tangent angle. On each branch considered below,
\[
 g_R(R)=0,\qquad \lim_{r\downarrow R}g_R'(r)=+\infty .
\]
We follow the solution until its first horizontal point as a graph $x=g_R(r)$. This is the first vertical point of the graph $r=u_R(x)$. We denote its $r$-coordinate by $\bar R$ and put
\begin{equation}\label{eq:xR}
 x_R=g_R(\bar R),\qquad g_R'(\bar R)=0.
\end{equation}
On $R<r<\bar R$, we have $g_R>0$ and $g_R'>0$.

For the \emph{inner family}, the initial radius satisfies $0<R<\sqrt{2(n-1)}$. For the \emph{outer family}, the initial radius is greater than $\sqrt{2n}$, and we write $R<-\sqrt{2n}$ for the initial value after reflection. In the first quadrant the two curves of horizontal points are therefore
\[
 L_1=\{(x_R,-\bar R):R<-\sqrt{2n}\},\qquad
 L_2=\{(x_R,\bar R):0<R<\sqrt{2(n-1)}\}.
\]
By Theorems~1 and~2 of \cite{Peng}, the first horizontal point exists and depends continuously on $R$ in each of these intervals, and the two curves intersect. At the horizontal point, equation~\eqref{eq:g} gives $g_R''(\bar R)=-x_R/2<0$.

\section{Estimates for the profile curves}
\subsection{Comparison with a circular arc}
The approximations used here grew out of a conjecture in Section~5.1 of the author's dissertation~\cite{PengThesis}. In the proof of the last theorem of \cite{Peng}, a sufficient inequality in the study of the outer family was
\[
 \left(\frac r2-\frac{n-1}{r}\right)+\frac14 gg'\le0,
 \qquad r<-\sqrt{2(n-1)} .
\]
This suggested looking for a curve that approximates both $g_R$ and its slope and for which the product $gg'$ is easy to compute. Indeed, $gg'=\tfrac12(g^2)'$. For a multiple of $\sqrt{R^2-r^2}$, and likewise for a multiple of $\sqrt{r^2-R^2}$, the square is affine in $r^2$ and the product is therefore a constant multiple of $r$. The first approximation is suggested by the spherical solution. The second gives a hyperbola for the inner family. We shall determine the multiples from the initial data and use the equation for $F$ to prove one-sided estimates by these approximations.

We first consider the outer family in $r<0$. To compare $g_R$ with a multiple of $\sqrt{R^2-r^2}$, we introduce the quotient
\[
 U(r)=\frac{g_R(r)}{\sqrt{R^2-r^2}},\qquad R<r<\bar R<0.
\]
This choice is motivated by earlier quotient comparisons for the profile curve equation. In the proof of Lemma~2 of \cite{KM}, Kleene and M{\o}ller study $u(x)/x$ through the sign of $xu'-u$. In Appendix~A of \cite{DK}, Drugan and Kleene compare a solution with the spherical solution by considering the quotient of their values and the quotient of their derivatives.

Differentiating $U$ gives
\[
 U'(r)=\frac{(R^2-r^2)g_R'(r)+r g_R(r)}{(R^2-r^2)^{3/2}}
 =\frac{g_R'(r)}{(R^2-r^2)^{3/2}}
   \left[R^2-\left(r^2-r\frac{g_R(r)}{g_R'(r)}\right)\right].
\]
Since $g_R'>0$, the sign of $U'$ is determined by the expression in square brackets. At $x=g_R(r)$ we have $u_R(x)=r$ and $u_R'(x)=1/g_R'(r)$. This leads us to define
\begin{equation}\label{eq:F}
 F(x)=u_R(x)^2-xu_R(x)u_R'(x).
\end{equation}
In particular, $F(0)=R^2$, and the derivative of the quotient takes the form
\begin{equation}\label{eq:Uprime}
 U'(r)=\frac{g_R'(r)}{(R^2-r^2)^{3/2}}\bigl[F(0)-F(g_R(r))\bigr].
\end{equation}
Thus it suffices to compare $F(x)$ with its initial value. We derive a second-order elliptic equation in one variable for $F$ and use it to determine the sign of $F'$. 

For $n=2$, the identity \eqref{eq:Fidentity} also appears as equation~(4) in Duan's paper~\cite{Duan}.

\begin{lemma}\label{lem:F}
Write $u=u_R$. Then \eqref{eq:u} implies
\begin{align}
 u''&=-\frac{F-2(n-1)}{2u}\bigl(1+(u')^2\bigr),\label{eq:uF}\\
 F'&=uu'+\frac x2\left[
 F-2(n-1)+(F-2n)(u')^2\right],\label{eq:Fprime}\\
 F''-\frac{x(1+(u')^2)}2F'
 &=xu'u''(F-2n).\label{eq:Fidentity}
\end{align}
On the initial branch of the inner family, for $0<x<x_R$,
\begin{equation}\label{eq:Finner}
 F<R^2<2(n-1),\qquad F'<0,\qquad u'>0,\quad u''>0.
\end{equation}
On the reflected branch of the outer family in the negative half-plane, for $0<x<x_R$,
\begin{equation}\label{eq:Fouter}
 F>R^2>2n,\qquad F'>0,\qquad u'>0,\quad u''>0.
\end{equation}
\end{lemma}
\begin{proof}
Substituting $xu'-u=-F/u$ into \eqref{eq:u} gives \eqref{eq:uF}.
Direct differentiation of \eqref{eq:F} yields
\[
 F'=uu'-x(u')^2-xuu'',
\]
and substitution of \eqref{eq:uF} then gives \eqref{eq:Fprime}.
Differentiating \eqref{eq:Fprime} once more, we obtain
\begin{align*}
 F''={}&(u')^2+uu''
 +\frac12\left[F-2(n-1)+(F-2n)(u')^2\right]\\
 &+\frac x2(1+(u')^2)F'+x(F-2n)u'u''.
\end{align*}
The first line vanishes by \eqref{eq:uF}, proving \eqref{eq:Fidentity}.
We now use the maximum principle to determine the sign of $F'$.
Since $F(0)=R^2$ and $F'(0)=0$, equation~\eqref{eq:Fidentity} gives
$F''(0)=0$. Thus $F'(x)/x\to0$ as $x\downarrow0$. Dividing
\eqref{eq:Fidentity} by $x^2$ and using $u'(x)/x\to u''(0)$, we obtain
\[
 \lim_{x\downarrow0}\frac{F''(x)}{x^2}
 =u''(0)^2(R^2-2n),\qquad
 u''(0)=\frac{2(n-1)-R^2}{2R}>0.
\]

For the inner family, $R^2<2(n-1)$, so $F''<0$ and hence $F'<0$
for all sufficiently small $x>0$. Suppose that $x_0\in(0,x_R)$ is
the first positive zero of $F'$. Then $F''(x_0)\ge0$, since $F'<0$
on $(0,x_0)$. On the other hand, $F\le R^2<2(n-1)$ on $[0,x_0]$.
Since $u>0$, equation~\eqref{eq:uF} gives $u''>0$ there, and hence
$u'(x_0)>0$. Evaluating \eqref{eq:Fidentity} at $x_0$ gives
\[
 F''(x_0)=x_0u'(x_0)u''(x_0)\bigl(F(x_0)-2n\bigr)<0,
\]
a contradiction. Thus $F'<0$ and $F<R^2$ on $(0,x_R)$, and
\eqref{eq:uF} yields $u''>0$ and $u'>0$ throughout this interval.

For the reflected outer family, $R^2>2n$, so $F''>0$ and hence $F'>0$
for all sufficiently small $x>0$. At a first positive zero
$x_0\in(0,x_R)$ of $F'$, we would have $F''(x_0)\le0$.
But $F\ge R^2>2n$ and $u<0$ on $[0,x_0]$, so \eqref{eq:uF} gives
$u''>0$ there and hence $u'(x_0)>0$. Now \eqref{eq:Fidentity} gives
$F''(x_0)>0$, again a contradiction. Thus $F'>0$ and $F>R^2$ on
$(0,x_R)$, and \eqref{eq:uF} again yields $u''>0$ and $u'>0$.
\end{proof}

\subsection{The hyperbolic estimate for the inner family}
For the inner family, put
\begin{equation}\label{eq:k}
 k_R:=2(n-1)-R^2>0
 \qquad(0<R<\sqrt{2(n-1)}).
\end{equation}
\begin{proposition}\label{prop:innerbounds}
For the inner family and $R<r<\bar R$, we have
\begin{align}
 \frac{g_R}{g_R'}&>\frac{r^2-R^2}{r},\label{eq:innerratio}\\
 g_R(r)&<\sqrt{\frac{2(r^2-R^2)}{k_R}},\label{eq:innerg}\\
 g_R'(r)&<\sqrt{\frac2{k_R}}\,
          \frac r{\sqrt{r^2-R^2}}.\label{eq:innerp}
\end{align}
In terms of $u_R$, the bound \eqref{eq:innerg} takes the form
\begin{equation}\label{eq:hyperbola}
 u_R(x)^2>R^2+\frac{k_Rx^2}{2},\qquad 0<x<x_R.
\end{equation}
The strict inequality \eqref{eq:innerg} also holds at the first horizontal point.
\end{proposition}
\begin{proof}
Using $u'=1/g_R'$ and \eqref{eq:Finner}, we obtain
\[
 r^2-\frac{g_Rr}{g_R'}<R^2,
\]
which proves \eqref{eq:innerratio}. Therefore
\[
 \frac{g_R'}{g_R}<\frac r{r^2-R^2}
 =\frac d{dr}\log\sqrt{r^2-R^2},
\]
so $g_R/\sqrt{r^2-R^2}$ is strictly decreasing.
On the other hand, the original equation at the initial point gives
\[
 u_R''(0)=\frac{k_R}{2R},\qquad
 u_R(x)=R+\frac{k_R}{4R}x^2+O(x^4).
\]
Consequently,
\[
 \lim_{r\downarrow R}\frac{g_R(r)}{\sqrt{r^2-R^2}}
 =\sqrt{\frac2{k_R}}.
\]
This proves \eqref{eq:innerg}. Substituting it back into
$g_R'<g_Rr/(r^2-R^2)$ gives \eqref{eq:innerp}.
Equation \eqref{eq:hyperbola} is the inverse-graph formulation of
\eqref{eq:innerg}.

At $\bar R$ the ratio is bounded above by its value at any fixed interior point, which is already strictly below its initial limit.
\end{proof}

\subsection{The outer family and the location of the intersections}
For the outer family, let $S>\sqrt{2n}$ be the initial radius, so that $R=-S$ after reflection. Put
\begin{equation}\label{eq:K}
 k_{S}:=S^2-2(n-1)>2.
\end{equation}
\begin{proposition}\label{prop:outerbounds}
For $-S<r<\bar R<0$, we have
\begin{align}
 \frac{g_{-S}}{g_{-S}'}
 &>\frac{S^2-r^2}{-r},\label{eq:outerratio}\\
 g_{-S}(r)&<\sqrt{\frac{2(S^2-r^2)}{k_{S}}},\label{eq:outerg}\\
 g_{-S}'(r)&<\sqrt{\frac{2}{k_{S}}}\,
           \frac{-r}{\sqrt{S^2-r^2}}.\label{eq:outerp}
\end{align}
The strict inequality \eqref{eq:outerg} likewise extends to the first
horizontal point.
\end{proposition}
\begin{proof}
Equation \eqref{eq:Fouter} gives
$r^2-g_{-S}r/g_{-S}'>S^2$.
Since $r<0$, this gives \eqref{eq:outerratio}. Furthermore, \eqref{eq:Fouter} and \eqref{eq:Uprime} show that $U'<0$.
The expansion at the initial point,
\[
 u_{-S}(x)=-S+\frac{k_{S}}{4S}x^2+O(x^4)
\]
shows that the initial limit of $U$ is
$\sqrt{2/k_{S}}$. Since $U$ is strictly decreasing, this limit gives \eqref{eq:outerg} up to and including the first horizontal point. Substitution in \eqref{eq:outerratio} gives \eqref{eq:outerp}.
\end{proof}

The estimates above also give a direct bound for the product that occurs in the dissertation~\cite{PengThesis}. Since both factors are positive before the first horizontal point, multiplying \eqref{eq:outerg} by \eqref{eq:outerp}, and \eqref{eq:innerg} by \eqref{eq:innerp}, gives
\[
 \begin{aligned}
  0<g_{-S}(r)g_{-S}'(r)&<-\frac{2r}{k_{S}}
   &&\text{on the outer branch},\\
  0<g_R(r)g_R'(r)&<\frac{2r}{k_R}
   &&\text{on the inner branch}.
 \end{aligned}
\]
The right-hand sides are exactly the products obtained from the two approximating curves. They also give the correct leading values for the solutions at their initial points. Indeed, at $x=g_R(r)$ one has $g_R(r)g_R'(r)=x/u_R'(x)\to 1/u_R''(0)$ as $x\downarrow0$. This limit equals $2S/k_{S}$ on the outer branch and $2R/k_R$ on the inner branch.

\begin{corollary}\label{cor:strip}
Every intersection $(x,r)$ of $L_1$ and $L_2$
satisfies
\begin{equation}\label{eq:intersectionstrip}
 0<x<\sqrt2.
\end{equation}
\end{corollary}
\begin{proof}
Suppose that the intersection corresponds to the inner initial value
$R$ and the outer initial value $S$. The two strict endpoint estimates give
\[
 k_Rx^2<2(r^2-R^2),\qquad
 k_{S}x^2<2(S^2-r^2).
\]
Adding these inequalities and using $k_R+k_{S}=S^2-R^2>0$, we obtain
$(k_R+k_{S})x^2<2(k_R+k_{S})$.
\end{proof}

For the outer family, we also tried to estimate $g_R'$ by varying a supersolution of its elliptic equation.

\begin{remark}[Comparison by varying the supersolution]
Differentiating \eqref{eq:g}, we see that $p=g_R'$ satisfies the following equation for both families.
\begin{equation}\label{eq:slope-elliptic}
 \mathcal E[p]=
 \left(\frac{p'}{1+p^2}\right)'
 -\left(\frac r2-\frac{n-1}{r}\right)p'
 -\frac{n-1}{r^2}p=0 .
\end{equation}
The idea is to vary $\lambda$ until the supersolution first touches $p$ from above, as in Serrin's sweeping principle (see Lin~\cite[Theorem~2.5]{Lin1991}). For a similar comparison using positive multiples of a fixed function, see the proof of Proposition~1 in \cite{Sourdis2016}. On the outer branch with $R=-S$, take
\[
 P(r)=\lambda\,\frac{-r}{\sqrt{S^2-r^2}},\qquad \lambda>0.
\]
Substituting in \eqref{eq:slope-elliptic} and completing the square gives
\[
 \frac{\mathcal E[P]}P=
 -\frac{k_{S}\bigl(S^2-r^2+\lambda^2r^2-3S^2/k_{S}\bigr)^2
          +(4\lambda^2-9/k_{S})S^4}
 {2(S^2-r^2)(S^2-r^2+\lambda^2r^2)^2}.
\]
Thus $P$ is a strict supersolution, with $\mathcal E[P]<0$, whenever $\lambda>3/(2\sqrt{k_{S}})$.

To see why this gives an upper bound, observe that $P>p$ in the interior for all sufficiently large $\lambda$. Indeed, the ratio $p(r)\sqrt{S^2-r^2}/(-r)$ extends continuously to the closed interval. Its value at $r=-S$ is $\sqrt{2/k_{S}}$ by the initial expansion, and its value at $r=\bar R$ is zero. Decrease $\lambda$ from above. If the maximum of the ratio were greater than $3/(2\sqrt{k_{S}})$, the first contact would occur when $\lambda$ equals that maximum. Since $\sqrt{2/k_{S}}<3/(2\sqrt{k_{S}})$, neither endpoint could be the contact point. At the interior point of contact, $P-p$ has a local minimum equal to zero. Hence $P=p$, $P'=p'$, and $P''\ge p''$. At this point
\[
 \mathcal E[P]-\mathcal E[p]=\frac{P''-p''}{1+p^2}\ge0,
\]
contrary to $\mathcal E[P]<0$. We conclude that
\[
 g_R'(r)\le\frac{3}{2\sqrt{k_{S}}}\frac{-r}{\sqrt{S^2-r^2}},
 \qquad -S<r<\bar R .
\]
The quotient $U$ gives the smaller coefficient $\sqrt{2/k_{S}}$ in \eqref{eq:outerp}.
\end{remark}

\subsection{Intermediate initial radii and convexity of reflected profile curves}

\begin{proposition}\label{prop:middle-lower}
Suppose that $-\sqrt{2n}<R<-\sqrt{2(n-1)}$. On the connected branch
issuing from $R$ on which $g_R'>0$ and $g_R''<0$, one has
\begin{equation}\label{eq:middle-lower}
 g_R(r)>\sqrt{\frac{2}{R^2-2(n-1)}}\,\sqrt{R^2-r^2}.
\end{equation}
In particular, if this branch reaches $r=-\sqrt{2(n-1)}$, its height
there is strictly greater than $\sqrt2$.
\end{proposition}

\begin{proof}
The inverse graph $u$ has $u'=1/g_R'>0$ and
$u''=-g_R''/(g_R')^3>0$. Since $F(0)=R^2<2n$, the limit in the
proof of Lemma~\ref{lem:F} gives $F'<0$ for small $x>0$. At a first
positive zero $x_0$ of $F'$, we would have $F''(x_0)\ge0$, whereas
$F(x_0)<R^2<2n$ and \eqref{eq:Fidentity} give $F''(x_0)<0$.
Thus $F'<0$ and $F<R^2$ throughout the branch. By \eqref{eq:Uprime}, the same quotient $U=g_R/\sqrt{R^2-r^2}$ now satisfies $U'>0$.
The initial expansion
$u(x)=R-[R^2-2(n-1)]x^2/(4R)+O(x^4)$ gives
$R^2-u(x)^2=[R^2-2(n-1)]x^2/2+O(x^4)$.
Thus the quotient starts at $\sqrt{2/[R^2-2(n-1)]}$, proving
\eqref{eq:middle-lower}. Strictness at a regular endpoint follows by
first fixing an interior point and then using monotonicity of the
quotient. Substitution of $r=-\sqrt{2(n-1)}$ gives the last assertion.
\end{proof}

\begin{theorem}\label{thm:reflected-convex}
Let a simple closed solution of the profile curve equation lie in $r>0$ and
be invariant under $x\mapsto -x$. Its two intersections with $x=0$
have radii $a,b$ satisfying
\[
 0<a<\sqrt{2(n-1)}<\sqrt{2n}<b.
\]
The two arcs in $x>0$ are the initial inner and outer shooting arcs.
In particular, the closed profile curve is strictly convex.
\end{theorem}

\begin{proof}
Write $c=\sqrt{2(n-1)}$. The profile curve meets $x=0$ by reflection
symmetry and connectedness. At each such point the tangent line is
invariant under reflection. It must be horizontal, since a vertical
tangent would give the straight line $x=0$ by uniqueness.
With arclength measured from one of these points, reflection acts by
$s\mapsto-s$ modulo the length of the curve. It thus fixes precisely two
points. On the arc in $x>0$, every critical point of $x$ satisfies
$\ddot x=-x/2<0$ by \eqref{eq:arclength}. Hence there is a unique maximum
$X$. The two graphs $u_a(x)<u_b(x)$ for $0\le x<X$ have initial slopes
zero and meet at $X$. Their slopes there tend to $+\infty$ and $-\infty$,
respectively, by their order and the nondegeneracy of the maximum.

We first identify the upper graph. An initial radius below $c$ gives an
increasing graph by \eqref{eq:Finner}. If $c<b<\sqrt{2n}$, the initial
graph has an interior radial minimum by Theorem~1(ii) of \cite{Peng}.
At this minimum its radius is below $c$ by \eqref{eq:u} and uniqueness
for the cylinder. From the minimum onwards the graph is strictly convex
by Proposition~4 of \cite{DK}, so its slope cannot tend to $-\infty$.
The cylinder at $b=c$ has constant radius, and the sphere at
$b=\sqrt{2n}$ reaches $r=0$ at its vertical tangent.
Hence $b>\sqrt{2n}$, and the outer estimate
\eqref{eq:outerg} applies to $u_b$ after reflection in $r$.

For the lower graph the same explicit solutions exclude $a=c,\sqrt{2n}$,
and \eqref{eq:Fouter} after reflection excludes $a>\sqrt{2n}$, since
the graph would be decreasing. Suppose $c<a<\sqrt{2n}$.
The lower graph starts decreasing and has a minimum below $c$ before
its slope tends to $+\infty$. Let $x_c<X$ be its first crossing of $c$.
While $u_a\ge c$ on this initial descent, \eqref{eq:u} gives $u_a''<0$
for $x>0$, since $(n-1)/u_a-u_a/2\le0$ and $xu_a'<0$. Thus the
reflected inverse graph $g_{-a}$ satisfies the hypotheses of
\eqref{eq:middle-lower} up to $r=-c$. At the same $x_c$ the upper
graph still has radius $u_b(x_c)>u_a(x_c)=c$. Applying the two
estimates at this single value of $x$ gives
\[
 \begin{aligned}
 x_c=g_{-a}(-c)
   &>\sqrt{\frac{2(a^2-c^2)}{a^2-c^2}}=\sqrt2
      &&\text{by \eqref{eq:middle-lower}},\\
 x_c=g_{-b}(-u_b(x_c))
   &<\sqrt{\frac{2(b^2-u_b(x_c)^2)}{b^2-c^2}}<\sqrt2
      &&\text{by \eqref{eq:outerg}} .
 \end{aligned}
\]
This contradiction proves $a<c$.

Lemma~\ref{lem:F} now gives $u_a''>0$ and $u_b''<0$ up to their common vertical point. The curvature is nonzero there by $\ddot x=-X/2$ and at the two
axis crossings by the initial radii just determined. Reflection gives
strict convexity of the entire profile curve.
\end{proof}

\section{Slope estimates for the inner family and the initial radii of short branches}
\subsection{A power bound for the slope}
\begin{proposition}\label{prop:power}
Suppose $0<R<\sqrt{2(n-1)}$. For $0<x<x_R$ and $R<r<\bar R$, we have
\begin{equation}\label{eq:power}
 1+(u_R')^2>\left(\frac{u_R}{R}\right)^{k_R},
 \qquad
 (g_R')^2<\frac1{(r/R)^{k_R}-1}.
\end{equation}
In particular, if $k_R\ge2$, then
\begin{equation}\label{eq:strongp}
 (g_R')^2<
 \frac{2R^2}{k_R(r^2-R^2)}.
\end{equation}
If $k_R\ge1$, we also have
\begin{equation}\label{eq:gpbound}
 g_Rg_R'<\frac{2R}{k_R},\qquad
 (g_R')^2<\frac1{k_R(r/R-1)}.
\end{equation}
\end{proposition}
\begin{proof}
Equation \eqref{eq:uF} and $F<R^2$ give
\[
 \frac{2u_R''}{1+(u_R')^2}>\frac{k_R}{u_R}.
\]
Since $u_R'>0$, we may take $u_R$ as the independent variable. The left-hand
side is $d\log(1+(u_R')^2)/du_R$. Integrating from $R$ and using
$u_R'(0)=0$ gives the first inequality in \eqref{eq:power}. The second follows
by taking $r=u_R(x)$ and $g_R'(r)=1/u_R'(x)$.

If $k_R\ge2$, Bernoulli's inequality gives
\[
 (r/R)^{k_R}-1
 =\left(1+\frac{r^2-R^2}{R^2}\right)^{k_R/2}-1
 \ge\frac{k_R(r^2-R^2)}{2R^2},
\]
which proves \eqref{eq:strongp}. 

If $k_R\ge1$, set $t=r/R>1$.
Using \eqref{eq:power} and $g_R(R)=0$, we obtain
\[
 g_R(r)<R\int_1^t\frac{ds}{\sqrt{s^{k_R}-1}}
 \le\frac{2R}{k_R}\sqrt{t^{k_R}-1},
\]
where we used $s^{k_R-1}\ge1$.
Multiplication by $g_R'<1/\sqrt{t^{k_R}-1}$ gives the first inequality
in \eqref{eq:gpbound}. The second follows from
$t^{k_R}-1\ge k_R(t-1)$.
\end{proof}

\subsection{Initial radii of short branches}
\begin{proposition}\label{prop:short}
Suppose $0<R<\sqrt{2(n-1)}$. If the $x$-coordinate of the first
horizontal point of $g_R$ satisfies $x_R<\sqrt2$, then
\begin{equation}\label{eq:kthreshold}
 k_R>\sqrt{4n-3}-1.
\end{equation}
Consequently, for $n\ge3$,
\begin{equation}\label{eq:k2}
 x_R<\sqrt2\quad\Longrightarrow\quad k_R>2.
\end{equation}
\end{proposition}
\begin{proof}
Let $\theta=\arctan u_R'$. By \eqref{eq:hyperbola},
\[
 u_R(x)>\sqrt{R^2+k_Rx^2/2}.
\]
The function $v\mapsto(n-1)/v-v/2$ is strictly decreasing for $v>0$.
Thus, for $0<x<\min\{x_R,\sqrt2\}$,
\begin{align*}
 \theta'-\frac x2\tan\theta
 &=\frac{n-1}{u_R}-\frac{u_R}{2}\\
 &<\frac{k_R(1-x^2/2)}
          {2\sqrt{R^2+k_Rx^2/2}}
 \le\frac{k_R}{2R}(1-x^2/2).
\end{align*}
Suppose that $k_R/(2R)\le1/\sqrt2$. Let
\[
 \theta_*(x)=\arcsin(x/\sqrt2).
\]
A direct computation gives
\[
 \theta_*'-\frac x2\tan\theta_*
 =\frac1{\sqrt2}\sqrt{1-x^2/2}
 \ge\frac{k_R}{2R}(1-x^2/2).
\]
Since $\theta(0)=\theta_*(0)=0$, comparison gives $\theta(x)<\theta_*(x)$
for $0<x<\min\{x_R,\sqrt2\}$. If $x_R<\sqrt2$, then
$\theta_*(x_R)<\pi/2$, whereas $\theta(x)\to\pi/2$ as $x\uparrow x_R$,
since $u_R$ has a vertical point there. This is a contradiction.
Hence $k_R/(2R)>1/\sqrt2$. Using $R^2=2(n-1)-k_R$, we obtain
\[
 k_R^2+2k_R-4(n-1)>0,
\]
which is \eqref{eq:kthreshold}.
For $n\ge3$, we have $\sqrt{4n-3}-1\ge2$.
\end{proof}

\begin{remark}
If $n=2$ and $x_R<\sqrt2$, then $\sqrt5-1<k_R=2-R^2<2$.
Thus the exponent $k_R/2$ in the proof of \eqref{eq:strongp} is less
than one. In this case we use the following estimate.
\end{remark}

\subsection{A sharper slope estimate in dimension two}
\begin{proposition}\label{prop:planar-slope}
Suppose that $n=2$ and $k_R\ge1$ for a solution in the inner family.
Then for $R<r<\bar R$,
\begin{equation}\label{eq:planar-slope}
 \frac{g_R(r)}{g_R'(r)}>2(r-R),\qquad
 1+\frac1{(g_R'(r))^2}>
 \left(\frac rR\right)^2
 \exp\!\left(\frac{(r-R)(r-3R)}2\right).
\end{equation}
\end{proposition}
\begin{proof}
Write $u=u_R$ and use $F=u^2-xuu'$ from \eqref{eq:F}.
In dimension two, \eqref{eq:uF} reads $2u''=(1+(u')^2)(2-F)/u$.
Differentiating with respect to $x$ and substituting for $u''$, we obtain
\[
 \frac{2u^2u'''}{1+(u')^2}
 =-u F'+u'(2-F)(1-F)>0 .
\]
Indeed, $u,u'>0$, $F'<0$ and $F<R^2=2-k_R\le1$ by
Lemma~\ref{lem:F}. Thus $u'$ is strictly convex. Since $u'(0)=0$,
we have $u'(s)<(s/x)u'(x)$ for $0<s<x$.
Integration yields $u(x)-R<xu'(x)/2$. At $r=u(x)$ we have
$x=g_R(r)$ and $u'(x)=1/g_R'(r)$, proving the first assertion.

Now use the logarithmic derivative from the proof of
Proposition~\ref{prop:power}. Since $F=r^2-rg_R/g_R'$,
\[
 \frac{d}{dr}\log\!\left(1+\frac{1}{(g_R')^2}\right)
 =\frac{2-F}{r}
 =\frac2r-r+\frac{g_R}{g_R'}
 >\frac2r+r-2R .
\]
The right-hand side exceeds $k_R/r$ by $(r-R)^2/r$. Since
$g_R'(R+)=+\infty$, integration from $R$ to $r$ gives
\[
 \log\!\left(1+\frac{1}{(g_R')^2}\right)>
 2\log\frac rR+\frac{(r-R)(r-3R)}2 .
\]
This proves the second inequality in \eqref{eq:planar-slope}.
\end{proof}

\section{Positivity of the angle comparison quantity}
For a solution $g_R$ of \eqref{eq:g}, consider the quantity
$\eta_R$ introduced in \cite{Peng},
\begin{equation}\label{eq:eta}
\begin{aligned}
 \eta_R={}&(1+(g_R')^2)
 \left(\frac{n-1}{r^2}+\frac12\right)\\
 &+2\left[
 \left(\frac r2-\frac{n-1}{r}\right)
 -\left(\frac R2-\frac{n-1}{R}\right)\right]g_R'g_R''.
\end{aligned}
\end{equation}
Using \eqref{eq:g} to eliminate $g_R''$, we obtain
\begin{equation}\label{eq:eta-normalized}
\begin{aligned}
 \frac{\eta_R}{1+(g_R')^2}
={}&\frac{n-1}{r^2}+\frac12\\
 &+\left[
 \left(\frac r2-\frac{n-1}{r}\right)
 -\left(\frac R2-\frac{n-1}{R}\right)\right]
 \left[2\left(\frac r2-\frac{n-1}{r}\right)(g_R')^2-g_Rg_R'\right].
\end{aligned}
\end{equation}
On either branch, $r$ and $R$ have the same sign and $r>R$. Hence
the first bracket is positive, since $r/2-(n-1)/r$ has derivative
$1/2+(n-1)/r^2>0$.

\subsection{The inner family up to the cylinder}
\begin{proposition}\label{prop:inner-cylinder}
If $k_R\ge1$, then $\eta_R>0$ on the portion of the initial branch where
$R<r\le\sqrt{2(n-1)}$.
\end{proposition}
\begin{proof}
Set $t=r/R>1$. The positive difference of coefficients in \eqref{eq:eta-normalized}
equals $(t-1)(R^2t+2(n-1))/(2Rt)$. Since $r/2-(n-1)/r\le0$, the upper bounds
for $(g_R')^2$ and $g_Rg_R'$ in \eqref{eq:gpbound} give
\begin{align*}
 \frac{\eta_R}{1+(g_R')^2}
 &>\frac{n-1}{R^2t^2}+\frac12+
 \frac{(t-1)(R^2t+2(n-1))}{2Rt}
 \left[\frac{R^2t^2-2(n-1)}{k_RRt(t-1)}-\frac{2R}{k_R}\right]\\
 &=\frac{(t-1)(2(n-1)-R^2t^2)}{2k_Rt^2}\ge0 .
\end{align*}
In the last equality we used $k_R=2(n-1)-R^2$. The estimate for
$g_Rg_R'$ is strict also when $r=\sqrt{2(n-1)}$. At a horizontal point,
$g_R'=0$ gives $\eta_R=1/2+(n-1)/r^2>0$.
\end{proof}

\begin{proposition}\label{prop:end-cylinder}
Suppose that $g_R$ belongs to the inner family. If the $r$-coordinate
of its first horizontal point satisfies $\bar R\le\sqrt{2(n-1)}$, then
$k_R>1$ and $\eta_R>0$ for $R<r\le\bar R$.
\end{proposition}
\begin{proof}
At the first horizontal point, \eqref{eq:innerg} gives
$x_R^2<2(\bar R^2-R^2)/k_R\le2$. Proposition~\ref{prop:short}
then gives $k_R>\sqrt{4n-3}-1>1$. Apply
Proposition~\ref{prop:inner-cylinder} along the whole branch.
\end{proof}

\subsection{The inner family beyond the cylinder}
\begin{theorem}\label{thm:inner-eta}
Suppose that $g_R$ belongs to the inner family and satisfies one of the
following conditions.
\begin{enumerate}[label=\textup{(\roman*)}]
\item $k_R\ge2$.
\item $n=2$ and $k_R\ge16/15$.
\end{enumerate}
Then $\eta_R(r)>0$ whenever $R<r\le\bar R$ and $g_R(r)\le\sqrt2$.
\end{theorem}
Both conditions imply $k_R\ge1$, so Proposition~\ref{prop:inner-cylinder}
applies for $r\le\sqrt{2(n-1)}$. At the first horizontal point,
$g_R'(\bar R)=0$ and \eqref{eq:eta} gives
$\eta_R(\bar R)=(n-1)/\bar R^2+1/2>0$.
It remains to consider $\sqrt{2(n-1)}<r<\bar R$ with $g_R(r)\le\sqrt2$.

\begin{proof}[Proof of \textup{(i)}]
Let
\[
 s=\sqrt{\frac{r^2-R^2}{k_R}}>1,\qquad z=\frac Rr\in(0,1).
\]
Since $r^2=R^2+k_Rs^2$ and $2(n-1)=R^2+k_R$, we have
\begin{align*}
 \frac r2-\frac{n-1}{r}
 &=\frac{k_R(s^2-1)}{2r},\\
 \left(\frac r2-\frac{n-1}{r}\right)
 -\left(\frac R2-\frac{n-1}{R}\right)
 &=\frac{k_R[1+z(s^2-1)]}{2R},\\
 \frac{n-1}{r^2}+\frac12
 &=\frac{s^2+1+z^2(s^2-1)}{2s^2}.
\end{align*}
By \eqref{eq:strongp}, the rescaled slope $y=k_R g_R'/(\sqrt2 R)$ satisfies
$0<y<1/s$. Using $g_R\le\sqrt2$ and $g_R'>0$ in \eqref{eq:eta-normalized},
we obtain
\begin{equation}\label{eq:inner-quadratic}
 \frac{\eta_R}{1+(g_R')^2}\ge
 \frac{s^2+1+z^2(s^2-1)}{2s^2}
 +[1+z(s^2-1)]\bigl[z(s^2-1)y^2-y\bigr].
\end{equation}

Suppose first that $2z(s^2-1)\le s$. Then $z(s^2-1)y^2-y$ is decreasing
on $[0,1/s]$. Substituting $y=1/s$ on the right-hand side of
\eqref{eq:inner-quadratic} and completing the square, we find
\begin{align*}
 s^2\frac{\eta_R}{1+(g_R')^2}
 &\ge\frac{s^2+1+z^2(s^2-1)}2
       +[1+z(s^2-1)][z(s^2-1)-s]\\
 &=\left[z(s^2-1)-\frac{s-1}{2}\right]^2
      +\frac{(s-1)^2}{4}+\frac{z^2(s^2-1)}{2}>0,
\end{align*}
since $s>1$.

Suppose now that $2z(s^2-1)>s$. The quadratic in brackets in
\eqref{eq:inner-quadratic} attains its minimum $-1/[4z(s^2-1)]$ at
$y=1/[2z(s^2-1)]$. Hence
\[
 \frac{\eta_R}{1+(g_R')^2}\ge
 \frac{n-1}{r^2}+\frac12-\frac{1+z(s^2-1)}{4z(s^2-1)}.
\]
To see that the right-hand side is positive, note that
\[
 4\left(\frac{n-1}{r^2}+\frac12\right)-1
 =1+\frac2{s^2}+\frac{2z^2(s^2-1)}{s^2}\ge1+\frac2{s^2}.
\]
It follows from $z(s^2-1)>s/2$ that
\[
 z(s^2-1)\left[4\left(\frac{n-1}{r^2}+\frac12\right)-1\right]-1
 >\frac s2+\frac1s-1\ge\sqrt2-1>0 .
\]
This proves \textup{(i)}.
\end{proof}

\begin{proof}[Proof of \textup{(ii)}]
Since $k_R=2-R^2\ge16/15$, we have $R^2\le14/15<1$. To complete the
square in \eqref{eq:eta-normalized}, note that
\[
 \left(\frac r2-\frac1r\right)^2-
 \left(\frac R2-\frac1R\right)^2
 =(r^2-R^2)\left(\frac14-\frac1{R^2r^2}\right).
\]
Thus
\begin{equation}\label{eq:planar-square}
\begin{aligned}
 \frac{\eta_R}{1+(g_R')^2}
 ={}&\left[\frac{g_R}{2}
 -\left(\frac r2-\frac1r+\frac{k_R}{2R}\right)g_R'\right]^2\\
 &+\frac1{r^2}+\frac12-\frac{g_R^2}{4}
 -(r^2-R^2)\left(\frac1{R^2r^2}-\frac14\right)(g_R')^2 .
\end{aligned}
\end{equation}
By hypothesis $g_R\le\sqrt2$. Integrating
$g_R'<\sqrt{R/[k_R(r-R)]}$ from \eqref{eq:gpbound} also gives
$g_R(r)<2\sqrt{R(r-R)/k_R}$. Hence
\begin{equation}\label{eq:planar-height}
 \frac12-\frac{g_R^2}{4}\ge
 \max\left\{0,\frac12-\frac{R(r-R)}{k_R}\right\}.
\end{equation}

If $Rr\ge2$, the last term of \eqref{eq:planar-square} is nonnegative
and the right-hand side is at least $1/r^2$. If $Rr<2$ and $r\ge3R$,
the exponential in \eqref{eq:planar-slope} is at least one. This gives
$(g_R')^2<R^2/(r^2-R^2)$. The quantity subtracted in the last term of
\eqref{eq:planar-square} is then strictly less than $1/r^2-R^2/4$.
Consequently $\eta_R/(1+(g_R')^2)>R^2/4$.

It remains to consider $\sqrt2\le r\le3R$ with $Rr<2$. Set
$t=(r-R)(3R-r)/4$. Then $0\le t\le R^2/4<1$.
Integration of $2/(1-t^2)\ge2$ gives $e^{-2t}\ge(1-t)/(1+t)$. We
apply this inequality to the exponential in \eqref{eq:planar-slope}.
Since
\[
 r^2(1-t)-R^2(1+t)
 =(r^2-R^2)\left[\frac{k_R}{2}+\frac{(r-R)^3}{4(r+R)}\right]>0 ,
\]
we may take reciprocals to obtain
\begin{equation}\label{eq:planar-cap}
 (g_R')^2<
 \frac{R^2\bigl[1+(r-R)(3R-r)/4\bigr]}
 {(r^2-R^2)\bigl[k_R/2+(r-R)^3/(4(r+R))\bigr]} .
\end{equation}
Substitute \eqref{eq:planar-cap} in the last term of
\eqref{eq:planar-square} and discard the nonnegative square.
After multiplication by $k_R/2+(r-R)^3/[4(r+R)]$, the terms involving
$1/r^2$ simplify to
\[
 \frac1{r^2}\left[\frac{k_R}{2}+\frac{(r-R)^3}{4(r+R)}
 -1-\frac{(r-R)(3R-r)}4\right]=-\frac{3R-r}{2(r+R)} .
\]
Since the multiplier is at least $k_R/2$, \eqref{eq:planar-height} gives
\begin{equation}\label{eq:planar-concave-bound}
 \left[\frac{k_R}{2}+\frac{(r-R)^3}{4(r+R)}\right]
 \frac{\eta_R}{1+(g_R')^2}>J(r),
\end{equation}
where
\begin{equation}\label{eq:planar-J}
 J(r)=\frac{R^2}{4}\left[1+\frac{(r-R)(3R-r)}4\right]
 -\frac{3R-r}{2(r+R)}
 +\max\left\{0,\frac{k_R}{4}-\frac{R(r-R)}2\right\}.
\end{equation}
The inequality in \eqref{eq:planar-concave-bound} is strict because
$Rr<2$ and \eqref{eq:planar-cap} is strict.

We claim that $J\ge0$ on $[\sqrt2,3R]$. The maximum in \eqref{eq:planar-J}
changes formula at $r=R+k_R/(2R)$. On either side of this point,
\[
 J''(r)=-\frac{R^2}{8}-\frac{4R}{(r+R)^3}<0 .
\]
The minimum of each concave piece occurs at an endpoint. At the
cylinder, $k_R/4-R(\sqrt2-R)/2=(\sqrt2-R)^2/4$. Substitution in
\eqref{eq:planar-J} gives
\begin{align*}
 16(R+\sqrt2)J(\sqrt2)
 &=(R+\sqrt2)\bigl[4R^2+R^2(\sqrt2-R)(3R-\sqrt2)
                       +4(\sqrt2-R)^2\bigr]-8(3R-\sqrt2)\\
 &=(\sqrt2-R)^2\bigl(8\sqrt2-5\sqrt2\,R^2-3R^3\bigr)>0 .
\end{align*}
Indeed $R<1$ makes the last factor greater than $3\sqrt2-3$.
At the other endpoint, \eqref{eq:planar-J} gives $J(3R)\ge R^2/4>0$.

If $R+k_R/(2R)$ lies in the interval, the last term of \eqref{eq:planar-J}
vanishes there.
Using $R+k_R/(2R)=(R^2+2)/(2R)$ in \eqref{eq:planar-J}, we find
\begin{align*}
 64(3R^2+2)J\left(R+\frac{k_R}{2R}\right)
 &=(3R^2+2)\bigl[16R^2+(2-R^2)(5R^2-2)\bigr]-32(5R^2-2)\\
 &=(2-R^2)^2(14-15R^2)\ge0 .
\end{align*}
The last inequality follows from $R^2\le14/15$. This proves the claim,
and the strict inequality in \eqref{eq:planar-concave-bound} gives
$\eta_R>0$ throughout the remaining interval.
\end{proof}

Before finding the proof above, we tried iterating an integral formula in dimension two. This method gives a computer-assisted proof of the conclusion of Theorem~\ref{thm:inner-eta}\textup{(ii)} in the range $k_R\ge\sqrt5-1$. The difficulty in carrying out this argument by hand is to verify the bounds obtained after the second iteration uniformly over the remaining parameter range.

\begin{remark}[Elliptic comparison and integral iteration in dimension two]
For the inner family in dimension two, we use a subsolution to obtain the initial lower bound for the integral iteration. With $n=2$ and $p=g_R'$ as in \eqref{eq:slope-elliptic}, write
\[
 v=\frac{p}{\sqrt{1+p^2}},\qquad v(R+)=1,\qquad v(\bar R)=0.
\]
Substitute $p=v/\sqrt{1-v^2}$ in \eqref{eq:slope-elliptic} and multiply by $(1-v^2)^{3/2}$. The resulting equation for the normalized slope is
\begin{equation}\label{eq:normalized-slope-elliptic}
 (1-v^2)v''+v(v')^2
 -\left(\frac r2-\frac1r\right)v'-\frac{v(1-v^2)}{r^2}=0 .
\end{equation}
Its leading coefficient is positive wherever $0\le v<1$. To apply the elliptic operator method from below, consider $\ell(r)=2R/r-1$ on $R<r<2R$. There $0<\ell<1$. Since $\ell'=-(1+\ell)/r$ and $\ell''=2(1+\ell)/r^2$, the left-hand side of \eqref{eq:normalized-slope-elliptic} evaluated at $\ell$ is
\[
       (1+\ell)\left(\frac1{r^2}+\frac12\right)>0 .
\]
Thus $\ell$ is a strict subsolution. The same calculation applies to $\ell=\lambda R/r-1$ wherever $0<\ell<1$. Increasing $\lambda$ from $1$ to $2$ raises these comparison functions towards $v$. For $\lambda=2$, we compare $\ell$ with $v$ up to the cylinder by the first-contact argument in Walter~\cite[\S~9, Lemma~I]{ode}. We use the first-order form of \eqref{eq:g},
\begin{equation}\label{eq:normalized-slope-first}
 v'=\left(\frac r2-\frac1r\right)v-\frac{g_R}{2}\sqrt{1-v^2}.
\end{equation}
Indeed $v(R+)=\ell(R)=1$ and $v'(R+)=-k_R/(2R)>-2/R=\ell'(R)$. At a first subsequent contact where $\ell>0$, $r\le\sqrt2$ and $g_R\le\sqrt2$, equation~\eqref{eq:normalized-slope-first} would give
\[
 v'-\ell'=\frac1r+\frac r2\ell-\frac{g_R}{2}\sqrt{1-\ell^2}>0 .
\]
This contradicts $v'-\ell'\le0$ at the first contact from above. Consequently $v\ge\max\{0,2R/r-1\}$ up to the cylinder wherever $g_R\le\sqrt2$. In terms of the original slope, this gives
\[
 g_R'(r)>\frac{2R-r}{2\sqrt{R(r-R)}}
 \qquad\bigl(R<r<\min\{2R,\sqrt2,\bar R\},\quad g_R(r)\le\sqrt2\bigr).
\]
Beyond the cylinder the iteration starts with the lower bound zero.

Multiplying \eqref{eq:normalized-slope-first} by $r e^{-r^2/4}$ and integrating gives
\[
 r e^{-r^2/4}v(r)
 =R e^{-R^2/4}
 -\frac12\int_R^r s e^{-s^2/4}g_R(s)\sqrt{1-v(s)^2}\,ds .
\]
On the first pass, the slope bound \eqref{eq:power} gives an upper bound for $g_R$ by integration. This and the preceding lower bound for $v$ give an upper bound for the integrand, hence a lower bound for $v(r)$. Integrating $g_R'=v/\sqrt{1-v^2}$ now improves the lower bound for $g_R$. On the second pass, this lower bound for $g_R$ and the upper bound for $v$ from \eqref{eq:power} bound the integrand from below, giving an improved upper bound for $v(r)$ and hence for $g_R'(r)$. Substitution in \eqref{eq:eta-normalized} and interval estimates on the remaining compact range of parameters give the required sign. The proof of Theorem~\ref{thm:inner-eta}(ii) uses only scalar inequalities and also applies when $16/15\le k_R<\sqrt5-1$.
\end{remark}

\subsection{The outer family}
\begin{theorem}\label{thm:outer-eta}
Let $n\ge2$ and $S>\sqrt{2n}$. On the reflected outer branch,
$\eta_{-S}(r)>0$ for $-S<r\le\overline{-S}$ whenever $g_{-S}(r)\le\sqrt2$.
Moreover, $\eta_{-S}(r)>0$ at every point of this branch with
$-S<r\le-\sqrt{2(n-1)}$.
\end{theorem}
\begin{proof}
At the first horizontal point of $g_{-S}$, \eqref{eq:eta} gives
$\eta_{-S}=(n-1)/r^2+1/2>0$. We may therefore assume that
$-S<r<\overline{-S}<0$, where $g_{-S}>0$ and $g_{-S}'>0$.
Recall that $-S/2+(n-1)/S=-k_{S}/(2S)$. Since $r/2-(n-1)/r$ is strictly
increasing for $r<0$, the first bracket in \eqref{eq:eta-normalized}
is positive for $R=-S$.

Suppose first that $-S<r\le-\sqrt{2(n-1)}$. By \eqref{eq:outerg} and
\eqref{eq:outerp},
\[
 (g_{-S}')^2<\frac{2r^2}{k_{S}(S^2-r^2)},\qquad
 g_{-S}g_{-S}'<-\frac{2r}{k_{S}}.
\]
Since $r/2-(n-1)/r\le0$, it follows that
\begin{align*}
 2\left(\frac r2-\frac{n-1}{r}\right)(g_{-S}')^2-g_{-S}g_{-S}'
 &>\frac{2r}{k_{S}}
       \left[\frac{r^2-2(n-1)}{S^2-r^2}+1\right]
 =\frac{2r}{S^2-r^2}.
\end{align*}
The strict estimate for $g_{-S}g_{-S}'$ also holds when
$r=-\sqrt{2(n-1)}$. Substitution in \eqref{eq:eta-normalized} gives
\begin{align*}
 \frac{\eta_{-S}}{1+(g_{-S}')^2}
 &>\frac{n-1}{r^2}+\frac12+
       \frac{r^2-2(n-1)+k_{S}r/S}{S^2-r^2}\\
 &=\frac{(S+r)[Sr^2+2(n-1)(S-2r)]}{2Sr^2(S-r)}>0 ,
\end{align*}
where we used $k_{S}=S^2-2(n-1)$ and $-S<r<0$.
This proves the second assertion.

It remains to consider $-\sqrt{2(n-1)}<r<0$ with $g_{-S}(r)\le\sqrt2$.
Let
\[
 s=\sqrt{\frac{S^2-r^2}{k_{S}}}>1,\qquad z=\frac{-r}{S}\in(0,1).
\]
Since $k_{S}(s^2-1)=2(n-1)-r^2$ and $k_{S}s^2=S^2(1-z^2)$, we have
\begin{align*}
 \frac r2-\frac{n-1}{r}
 &=\frac{k_{S}(s^2-1)}{-2r},\\
 \left(\frac r2-\frac{n-1}{r}\right)
 -\left(-\frac S2+\frac{n-1}{S}\right)
 &=\frac{k_{S}(s^2-1+z)}{-2r},\\
 \frac{n-1}{r^2}+\frac12
 &=1+\frac{(s^2-1)(1-z^2)}{2s^2z^2}>1.
\end{align*}
By \eqref{eq:outerp}, $y=k_{S} g_{-S}'/(\sqrt2(-r))$ satisfies $0<y<1/s$.
Using $g_{-S}\le\sqrt2$ in \eqref{eq:eta-normalized} gives
\[
 \frac{\eta_{-S}}{1+(g_{-S}')^2}\ge
 1+\frac{(s^2-1)(1-z^2)}{2s^2z^2}
 +(s^2-1+z)\bigl[(s^2-1)y^2-y\bigr].
\]

Suppose that $2(s^2-1)\le s$. Then $(s^2-1)y^2-y$ is decreasing on
$[0,1/s]$. Substituting $y=1/s$ gives
\begin{equation}\label{eq:outer-E}
 s^2\frac{\eta_{-S}}{1+(g_{-S}')^2}
 \ge s^2+\frac{(s^2-1)(1-z^2)}{2z^2}
       +(s^2-1+z)(s^2-1-s).
\end{equation}
For fixed $s>1$, the derivative of the right-hand side with respect to
$z$ is
\[
 -\frac{s^2-1}{z^3}+s^2-1-s
 =-s+(s^2-1)(1-z^{-3})<0 \qquad (0<z<1).
\]
Its value at $z=1$ is $s^2+s^2(s^2-1-s)=s^3(s-1)>0$.
Thus $\eta_{-S}>0$ in this case.

Finally, suppose that $2(s^2-1)>s$. The minimum of $(s^2-1)y^2-y$
is $-1/[4(s^2-1)]$, attained at $y=1/[2(s^2-1)]$. Hence
\[
 \frac{\eta_{-S}}{1+(g_{-S}')^2}\ge
 \frac{n-1}{r^2}+\frac12-\frac14-\frac{z}{4(s^2-1)}
 >\frac34-\frac1{4(s^2-1)}>\frac14 ,
\]
where we used $(n-1)/r^2+1/2>1$, $z<1$, and $s^2-1>s/2>1/2$.
\end{proof}

\begin{corollary}\label{cor:short-branch-eta}
Let $n\ge2$ and let $g_R$ belong to the inner or the reflected outer family.
If the $x$-coordinate of its first horizontal point satisfies $x_R<\sqrt2$,
then $\eta_R>0$ for $R<r\le\bar R$.
\end{corollary}
\begin{proof}
Since $g_R$ increases up to its first horizontal point,
$g_R(r)\le x_R<\sqrt2$ throughout the branch.
For an inner branch, Proposition~\ref{prop:short} gives $k_R>2$ if
$n\ge3$ and $k_R>\sqrt5-1>16/15$ if $n=2$. The conclusion follows from Theorem~\ref{thm:inner-eta}. For a reflected outer branch, take
$R=-S$ in Theorem~\ref{thm:outer-eta}.
\end{proof}

\section{Monotonicity and uniqueness of the intersection}
\label{sec:preprint-shooting}

\begin{theorem}\label{thm:shoot-single-intersection}
Let $n\ge2$. In the strip $0<x<\sqrt2$, the $r$-coordinate is a strictly decreasing function of $x$ along $L_1$ and a strictly increasing function of $x$ along $L_2$. The two curves intersect at exactly one point in the first quadrant.
\end{theorem}
\begin{proof}
For either family, suppose that $x_R<\sqrt2$. By Corollary~\ref{cor:short-branch-eta}, $\eta_R>0$ on $R<r\le\bar R$. Lemma~10(ii) of \cite{Peng} applies to the solution with initial slope $+\infty$. The angle comparison in the proof of Theorem~3 of \cite{Peng} then shows that $x_R$ and $\bar R$ are both strictly increasing functions of $R$ in a neighborhood of this initial value.

We show that the set of parameters for which $x_R<\sqrt2$ is an interval. On each of its connected components, local strict increase implies that $x_R$ is strictly increasing throughout the component. If its left endpoint were an interior point of the parameter range, continuity would give $x_R=\sqrt2$ at that endpoint. Taking the limit from the right would then give $x_R\ge\sqrt2$ throughout the component, a contradiction. Thus each nonempty component extends to the left endpoint of the parameter range, and there can be at most one. For each family this set is nonempty, since the curves intersect by \cite{Peng} and Corollary~\ref{cor:strip} places every intersection in the strip.

It follows that, throughout its part in the strip, $L_2$ is a graph with $\bar R$ strictly increasing in $x_R$. For $L_1$ the radius in the first quadrant is $-\bar R$, which is strictly decreasing in $x_R$. On the common interval of $x$-values, the radius on $L_1$ minus the radius on $L_2$ is therefore strictly decreasing and vanishes at most once. Together with the existence of an intersection and Corollary~\ref{cor:strip}, this proves the theorem.
\end{proof}

\begin{proof}[Proof of Theorem~\ref{thm:main}]
Corollary~\ref{cor:short-branch-eta} gives the assertion about $\eta_R$, and Theorem~\ref{thm:shoot-single-intersection} gives the unique intersection of $L_1$ and $L_2$. By Theorem~\ref{thm:reflected-convex}, every embedded closed profile curve with the stated symmetry gives such an intersection.

Conversely, at an intersection $(x,r)$ with $r>0$, the two arcs, written as inverse graphs in the first quadrant, have the same value $x$ and derivative zero. Uniqueness for \eqref{eq:g} therefore joins them smoothly. The lower graph is strictly increasing and the upper graph is strictly decreasing before they meet. Reflecting across the $r$-axis closes a simple smooth curve, since both arcs meet this axis orthogonally. Rotation about the $x$-axis gives the desired embedded self-shrinking torus.
\end{proof}

\section*{Acknowledgments}
The author thanks Dr.\ Qi Sun for informing him of recent progress on the uniqueness problem and Yile Liu for sharing his manuscript. The author is grateful to the AI assistant for pointing out that Duan~\cite{Duan} also obtained equation~\eqref{eq:Fidentity} for $F$ when $n=2$.

\section*{Use of artificial intelligence}
The author used an AI assistant as a reasoning tool in exploring the estimates. The assistant also helped with drafting and revising the English text.

\bibliographystyle{plain}
\bibliography{references}
\end{document}